\documentclass[lettersize,journal]{IEEEtran}
\usepackage{amsmath,amsfonts}
\usepackage{algorithmic}
\usepackage{algorithm}
\usepackage{array}
\usepackage[caption=false,font=normalsize,labelfont=sf,textfont=sf]{subfig}
\usepackage{textcomp}
\usepackage{stfloats}
\usepackage{url}
\usepackage{verbatim}
\usepackage{graphicx}
\usepackage{cite}
\usepackage{booktabs}
\usepackage{multirow}
\begin{document}

\title{Ensemble Incremental Online Learning for Transferring Data-Driven Magnetotelluric Inversion to New Geologic Settings}

\author{Jae Deok Kim, Sai Ravela, Rob. L. Evans

\thanks{Jae Deok Kim and Sai Ravela are with the Department of Earth, Atmospheric and Planetary Sciences, Massachusetts Institute of Technology, Cambridge, MA 02139 USA (e-mail: kimjd@mit.edu).}
\thanks{Rob L. Evans is with the Department of Geology and Geophysics, Woods Hole Oceanographic Institution, Woods Hole, MA 02543 USA.}
}

\markboth{IEEE GEOSCIENCE AND REMOTE SENSING LETTERS}%
{}

\maketitle

\begin{abstract}
Ensemble-based methods for inverse problems are computationally efficient, but their estimates remain in the span of the prior ensemble and depend on the ensemble statistics, which limits their transferability to new geologic settings. We propose Ensemble Incremental Online Learning (EnsIOL), which adapts a prior ensemble to a new setting by augmenting a catalog of models and their simulated responses. For each observation, the ensemble conditional Gaussian process (EnsCGP) conditions the nearest catalog members on the data, and members of the resulting ensemble that the catalog represents poorly are simulated with the true forward operator and added to the catalog, without gradients or retraining. On 100 synthetic magnetotelluric (MT) cases from a setting whose statistics differ from the prior's, about 1{,}500 additional forward model calls per case reduce the typical multiplicative error in resistivity from a factor of 7.9 to 3.2 and normalized data misfit from 3.65 to 0.99. Iterative ensemble inversion (ES-MDA) with the same number of calls reaches an error factor of 4.3 and a misfit of 1.09, and models added to the catalog by Markov chain Monte Carlo (MCMC) with 20{,}000 calls reach 4.6 and 1.75. On field MT data from Kilauea Volcano, Hawaii, augmenting a catalog derived from Gabbs Valley, Nevada, lowers the data misfit at all stations, from a mean of 3.10 to 1.41. At a station near a borehole with an induction resistivity log, the estimate follows the induction log's depth trend and indicates a conductive layer at about 1.2~km depth, consistent with a published 3D inversion.
\end{abstract}

\begin{IEEEkeywords}
Ensemble methods, inverse problems, magnetotellurics, uncertainty quantification, domain adaptation
\end{IEEEkeywords}

\section{Introduction}
\label{sec:intro}
\IEEEPARstart{I}{nverse} problems in the Earth sciences seek to estimate model parameters from indirect, noisy, and sparse data through a forward operator that is often nonlinear, so many models can explain the same observations \cite{tarantola_GeneralDiscreteInverse_2005, stuart_InverseProblemsBayesian_2010}. Regularized deterministic inversion returns a single model without its uncertainty \cite{constable_OccamsInversionPractical_1987}, whereas Markov chain Monte Carlo (MCMC) samples the posterior \cite{stuart_InverseProblemsBayesian_2010} at a cost dominated by forward evaluations that, for standard samplers, rises with the number of parameters \cite{cotter_MCMCMethodsFunctions_2013}, which becomes prohibitive for costly 2D and 3D problems.

Ensemble Kalman methods are an efficient alternative. Each update adjusts the ensemble members toward the observations using covariances computed from the ensemble, requires no derivatives of the forward operator, and runs its simulations in parallel. Introduced for ocean state estimation \cite{evensen_SequentialDataAssimilation_1994}, these methods were extended to inverse problems \cite{evensen_AnalysisIterativeEnsemble_2018}, including frequency domain electromagnetic inversion \cite{narciso_ComparisonKalmanEnsemble_2022}. For nonlinear problems they approximate the posterior through its mean and covariance \cite{calvello_EnsembleKalmanMethods_2025}. The ensemble mean and covariance define a joint Gaussian distribution over models and simulated responses, and conditioning it on the observations gives the ensemble conditional Gaussian process (EnsCGP) \cite{ravela_EnsembleconditionalGaussianProcesses_2026, kim_NPI_2026}.

For nonlinear problems the ensemble Kalman update is iterated, and in standard form each iteration replaces the ensemble, so earlier members and their simulations are not kept for later observations. Moreover, each update adds to every member a linear combination of ensemble anomalies, so the ensemble remains in the affine span of the initial one \cite{iglesias_EnsembleKalmanMethods_2013, chada_ParameterizationsEnsembleKalman_2018, calvello_EnsembleKalmanMethods_2025}. In the Neuro-Physical Inverter (NPI) \cite{kim_NPI_2026}, a modular framework for geophysical inversion, structured data misfit from EnsCGP persisted where the prior did not span the relevant structure. A residual neural network was shown capable of reducing the residual, but misfit at field stations was attributed in part to prior misspecification. A prior from a different geologic setting can fail in two ways: its span may exclude the relevant structure, or it may span the structure but weight it as a rare event, so that the models that explain the data lie in the tails of the prior and an update built from the members nearest to the observation stays close to the prior.

Existing remedies mostly act on the ensemble statistics or the initial ensemble. Multiplicative inflation rescales the spread within the span, whereas additive inflation and localization add variability outside it \cite{whitaker_EvaluatingMethodsAccount_2012, tong_LocalizedEnsembleKalman_2023} with a prescribed structure not conditioned on the observations. Analog methods select members from a fixed catalog \cite{lguensat_AnalogDataAssimilation_2017}, an adaptive method adds one member per cycle by back projecting analysis residuals \cite{song_AdaptiveApproachMitigate_2010}, surrogate models emulate the forward operator \cite{cleary_CalibrateEmulateSample_2021}, and active learning selects which simulations to run \cite{jiang2025lasselearningactivesampling}. To our knowledge, none of these approaches draws candidates from the ensemble conditioned on the observation, simulates them with the true forward operator, and stores them in a catalog that later observations can use.

We propose Ensemble Incremental Online Learning (EnsIOL), which maintains a catalog of models and simulated responses that serves as the prior ensemble. For each observation, EnsCGP alternates between data space and model space to condition the nearest catalog members on the observation and correct the resulting ensemble (Fig.~\ref{fig:mechanism}). Corrected members poorly represented in the catalog are simulated with the true forward operator and added, and the cycle repeats. In the experiments, the catalog is augmented separately for each observation, starting from the original catalog, although the added models are stored and could serve later observations. Added members stay in the span of the original catalog, so EnsIOL addresses only the second failure mode, a prior that spans the relevant structure but weights it poorly. We compare EnsIOL with ES-MDA, an iterative ensemble inversion, and with MCMC as a source of catalog members, on synthetic test cases and apply it to field data from Kilauea Volcano, Hawaii, with a prior derived from Gabbs Valley, Nevada. The formulation requires only a forward operator and we demonstrate it on 1D magnetotelluric (MT) inversion.

\section{Methodology}
\label{sec:methodology}
\subsection{Notation and the EnsCGP gain}
A model $\mathbf{m}\in\mathbb{R}^{n_m}$ is the natural logarithm of resistivity in $n_m$ layers, and the forward operator $F$ maps it to its response $\mathbf{d}=F(\mathbf{m})\in\mathbb{R}^{n_d}$, which for MT stacks the log apparent resistivity and phase at $n_f$ frequencies ($n_d=2n_f$). An observation $\mathbf{y}$ has the same form, with a diagonal error covariance $\mathbf{R}$. An ensemble of $N$ members drawn from the catalog, a set of models paired with their simulated responses, is stored as matrices $\mathbf{A}\in\mathbb{R}^{n_m\times N}$ and $\mathbf{D}\in\mathbb{R}^{n_d\times N}$ whose column $j$ holds a model and its response. The ensemble means are $\bar{\mathbf{a}}$ and $\bar{\mathbf{d}}$, and the anomalies are $\mathbf{A}'=\mathbf{A}-\bar{\mathbf{a}}\mathbf{1}^{\top}$ and $\mathbf{D}'=\mathbf{D}-\bar{\mathbf{d}}\mathbf{1}^{\top}$, with $\mathbf{1}$ a vector of ones. The EnsCGP gain is the Kalman gain computed from the ensemble,
\begin{equation}
\begin{aligned}
\mathbf{K}&=\mathbf{C}_{AD}\left(\mathbf{C}_{DD}+\mathbf{R}\right)^{-1},\\
\mathbf{C}_{AD}&=\frac{\mathbf{A}'\mathbf{D}'^{\top}}{N-1},\quad
\mathbf{C}_{DD}=\frac{\mathbf{D}'\mathbf{D}'^{\top}}{N-1},
\end{aligned}
\label{eq:gain}
\end{equation}
where $\mathbf{C}_{AD}\in\mathbb{R}^{n_m\times n_d}$ is the model--response cross-covariance and $\mathbf{C}_{DD}\in\mathbb{R}^{n_d\times n_d}$ the response covariance.

\subsection{EnsIOL iteration}
\label{sec:ensiol}
\begin{figure}[!htbp]
\centering
\includegraphics[width=0.72\columnwidth]{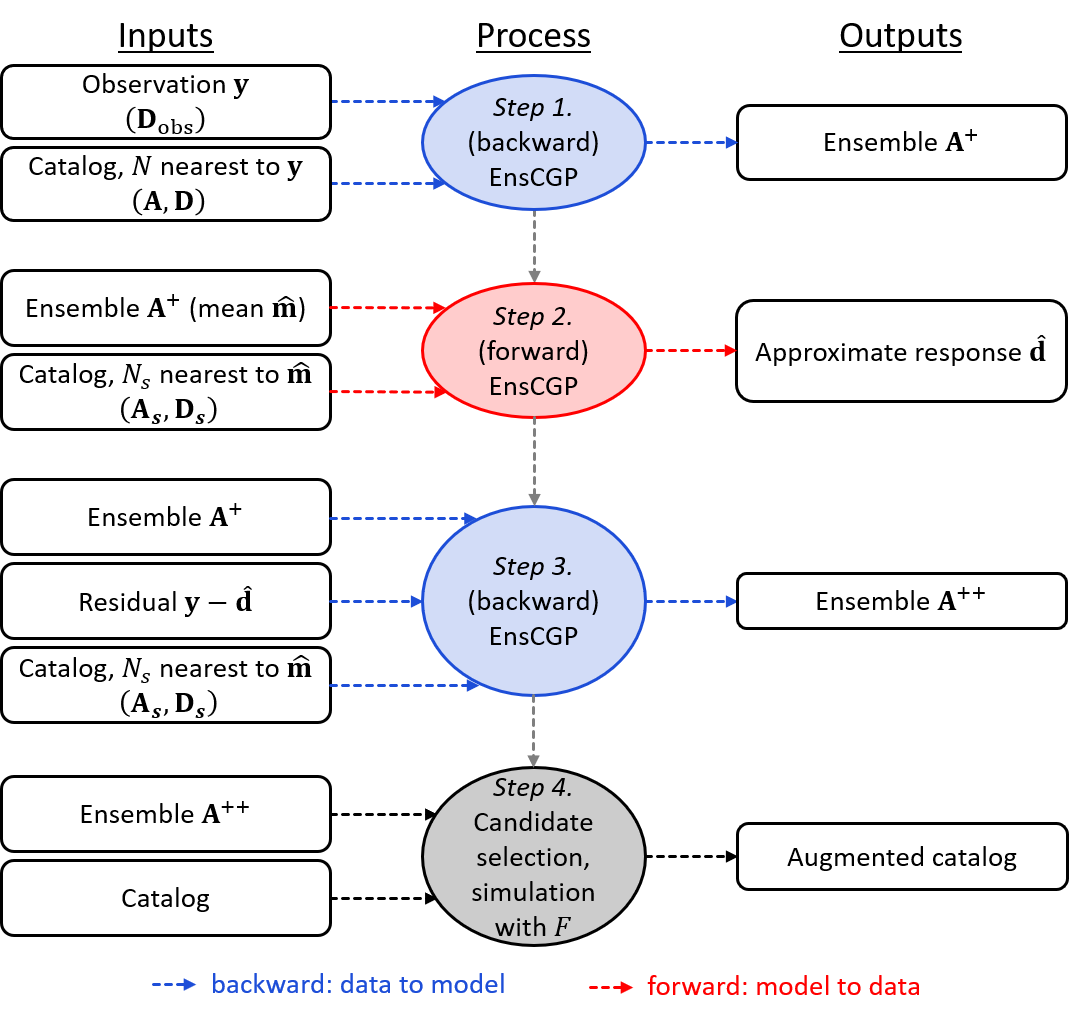}
\caption{
    EnsIOL iteration, with symbols and steps as in the text. Each step takes inputs (left), applies a process (center), and returns outputs (right). Blue: backward EnsCGP updates (data to model space); red: forward EnsCGP update (model to data space); black: Step 4, in which selected members of $\mathbf{A}^{++}$ are simulated with $F$ and added to the catalog.
}
\label{fig:mechanism}
\end{figure}

For each observation, EnsIOL starts from the original catalog, so results do not depend on observation order, and repeats four steps (Fig.~\ref{fig:mechanism}): two backward EnsCGP updates that condition models on data (Steps 1 and 3), a forward update that conditions responses on models (Step 2), and catalog augmentation (Step 4). Every nearest neighbor search uses the current catalog, including models added in earlier iterations.

\emph{Step 1 (backward update).} The $N$ catalog members whose responses are closest to $\mathbf{y}$ in cosine distance form $(\mathbf{A},\mathbf{D})$, and each member is conditioned on a perturbed observation $\mathbf{y}+\boldsymbol{\epsilon}_j$, $\boldsymbol{\epsilon}_j\sim\mathcal{N}(\mathbf{0},\mathbf{R})$, the columns of $\mathbf{D}_{\mathrm{obs}}$:
\begin{equation}
\mathbf{A}^{+}=\mathbf{A}+\gamma\,\mathbf{K}\left(\mathbf{D}_{\mathrm{obs}}-\mathbf{D}\right),
\label{eq:backward}
\end{equation}
where $\mathbf{K}$ is computed from $(\mathbf{A},\mathbf{D})$ and $\gamma\in(0,1]$ is a damping factor. The mean of $\mathbf{A}^{+}$ is $\hat{\mathbf{m}}$.

\emph{Step 2 (forward update).} To avoid simulating every member of $\mathbf{A}^{+}$, the response at $\hat{\mathbf{m}}$ is estimated from stored responses. The $N_s$ catalog models closest to $\hat{\mathbf{m}}$ in whitened coordinates $\mathbf{z}=\mathbf{S}^{-1}\mathbf{m}$, with $\mathbf{S}$ the diagonal matrix of per-layer standard deviations of the original catalog, form $(\mathbf{A}_s,\mathbf{D}_s)$ with means $\bar{\mathbf{a}}_s$ and $\bar{\mathbf{d}}_s$. Regressing their responses on their models gives
\begin{equation}
\hat{\mathbf{d}}=\bar{\mathbf{d}}_s+\mathbf{C}_{DA}\left(\mathbf{C}_{AA}+\varepsilon\mathbf{I}\right)^{-1}\left(\hat{\mathbf{m}}-\bar{\mathbf{a}}_s\right),
\label{eq:forward}
\end{equation}
where $\mathbf{C}_{AA}=\mathbf{A}_s'\mathbf{A}_s'^{\top}/(N_s-1)$ and $\mathbf{C}_{DA}=\mathbf{D}_s'\mathbf{A}_s'^{\top}/(N_s-1)$ are the covariance of the neighbor models and their cross-covariance with the responses, and $\varepsilon$ is a small ridge value.

\emph{Step 3 (correction).} The gain $\mathbf{K}_s$ of Eq.~\eqref{eq:gain}, computed from $(\mathbf{A}_s,\mathbf{D}_s)$, corrects $\mathbf{A}^{+}$ with the residual of the approximate response,
\begin{equation}
\mathbf{A}^{++}=\mathbf{A}^{+}+\gamma\,\mathbf{K}_s\left(\mathbf{y}-\hat{\mathbf{d}}\right)\mathbf{1}^{\top},
\label{eq:corrector}
\end{equation}

\emph{Step 4 (augmentation).} Selected members of $\mathbf{A}^{++}$ (Section~\ref{sec:candidate_selection}) are simulated with $F$ and added to the catalog for the next iteration.

\subsection{Candidate selection}
\label{sec:candidate_selection}
Each added member costs one forward call, so only members poorly represented in the catalog are admitted. A member of $\mathbf{A}^{++}$ is eligible if every layer has a resistivity between $5\times10^{-3}$ and $5\times10^{5}~\Omega$m, which excludes implausible models, and if it lies farther than $d_{\min}$ from every catalog model in the whitened coordinates of Step 2. We set $d_{\min}$ to $0.7$ times the typical neighbor spacing, the median over 2{,}000 random catalog models of the whitened distance to the nearest other model ($d_{\min}=1.07$ for a spacing of 1.53). Eligible members are ranked by whitened distance from the mean of $\mathbf{A}^{++}$, so that those at the edge of the corrected ensemble come first, and at most 50 are added per iteration. Eqs.~\eqref{eq:backward} and~\eqref{eq:corrector} add to each member a weighted sum of anomalies, so every candidate is an affine combination of catalog members, and the augmented catalog stays in the affine span of the original one.

\subsection{Stopping, cost, and estimate}
\label{sec:estimate}
Iteration stops when no member of $\mathbf{A}^{++}$ is eligible, when the root mean square change of the mean of $\mathbf{A}^{++}$ between iterations, in whitened coordinates, falls below $10^{-4}$, or after 100 iterations. The cost for an observation is the number of models added, each requiring one forward call beyond the models already stored in the catalog. The final estimate is the ensemble $\mathbf{A}^{+}$ of a single backward update (Eq.~\eqref{eq:backward} with $\gamma=1$) on the $N$ members of the augmented catalog nearest to the observation (reselected at each stage of augmentation). Its mean is the point estimate, and its spread measures the uncertainty under the EnsCGP approximation.

\section{Experiments and Results}
\label{sec:results}
Both experiments start from a catalog of 10{,}000 resistivity models and their responses at 37 frequencies, drawn from a Gauss--Markov random field (GMRF) prior built from 1D inversions of 81 MT stations in Gabbs Valley, Nevada \cite{kim_NPI_2026}. The prior is centered on the median log resistivity profile of the inversions and limited to their 30 leading principal components, interpolated onto the Kilauea grid (54 layers to about 11~km). The data error is a 10\% relative impedance error (standard deviations of 0.2 in log apparent resistivity and $5.7^{\circ}$ in phase). We use $N=N_s=500$, and $\gamma=0.5$ during augmentation. The nRMS data misfit is the noise normalized root mean square residual between the observation and the mean response of the final ensemble, whose members are simulated with the true forward operator once for scoring; these simulations are not counted in the cost. The uncertainty factor is $U=10^{h}$, with $h$ the half width of the central 95\% interval of the ensemble in $\log_{10}$ resistivity, averaged over layers \cite{kim_NPI_2026}. For the synthetic cases, the RMS error is the root mean square over layers of the ensemble mean minus the true $\log_{10}$ resistivity, so $10^{\mathrm{RMS}}$ is the typical multiplicative error in resistivity (the error factor), and the coverage is the fraction of layers whose truth lies inside the 95\% interval.

\subsection{Synthetic experiment}
\label{sec:synthetic}
The 100 test models are drawn from a GMRF that represents a new setting, with a resistive near surface, a conductor at about 1.1--1.8~km, a resistor at about 4.5--7~km, and a standard deviation increasing with depth from 0.5 to 0.9 in $\log_{10}$ resistivity. Each catalog model is the catalog mean plus a sum of 30 principal components weighted by coefficients, so the catalog spans a 30-dimensional affine subspace of the 54-dimensional model space. The span fixes which profiles the catalog can represent, and the prior distribution fixes how densely it samples them. The test models are smooth and lie in the span: projecting each onto the 30-dimensional catalog subspace leaves an RMS residual below 0.001 in $\log_{10}$ resistivity. Even so, the nearest catalog member lies a median of 3.0 typical neighbor spacings away, where the spacing is the distance between a catalog model and its nearest neighbor (Section~\ref{sec:candidate_selection}), and the best single member has a median RMS error of 0.58. Each observation is the simulated response of a test model plus Gaussian noise at the assumed error level.

We compare EnsIOL with a standard iterative ensemble method (ES-MDA) and with MCMC, which adds models to the same catalog under the same admission rule (Section~\ref{sec:candidate_selection}) and is scored by the same single EnsCGP update. This baseline isolates how candidates are generated and does not test EnsIOL against MCMC as an inversion method, which would need converged chains. The cost of each method is its number of forward model calls.

\emph{ES-MDA.} The ensemble smoother with multiple data assimilation \cite{emerick_EnsembleSmootherMultiple_2013} assimilates the observation four times with $\mathbf{R}$ multiplied by 28/3 ($\approx$ 9.33), 7, 4 and 2, so that their reciprocals sum to one. Each pass updates 500 members drawn at random from the catalog as in Eq.~\eqref{eq:backward}, clipped to the resistivity bounds, and adds nothing to the catalog. The starting responses are already stored, so the three later passes cost 1{,}500 calls. Fig.~\ref{fig:cost} varies the number of passes $n_a$ from 2 to 41, with $\mathbf{R}$ multiplied by $n_a$ in every pass (except $n_a=4$, which uses the schedule above), at $500(n_a-1)$ calls.

\emph{MCMC.} The preconditioned Crank--Nicolson (pCN) Metropolis sampler \cite{cotter_MCMCMethodsFunctions_2013} perturbs a state by a random step that leaves a Gaussian prior invariant, here the mean and covariance of the log resistivity of the catalog (rank 30), truncated to the resistivity bounds, so MCMC uses the same prior information as EnsIOL and its proposals remain essentially in the span of the catalog. Proposals outside the bounds are rejected without a forward call. Fifty chains, each started from a catalog member drawn at random among the 500 nearest to the observation, advance one proposal per round until 20{,}000 calls are used, with the step size adapted during the first 5{,}000 calls to keep the acceptance rate between 0.20 and 0.30. Because MCMC serves only as a source of candidates, no burn-in is discarded, and each accepted state, whose response is already computed, joins the catalog under the admission rule.

\begin{figure}[!t]
\centering
\includegraphics[width=0.88\columnwidth]{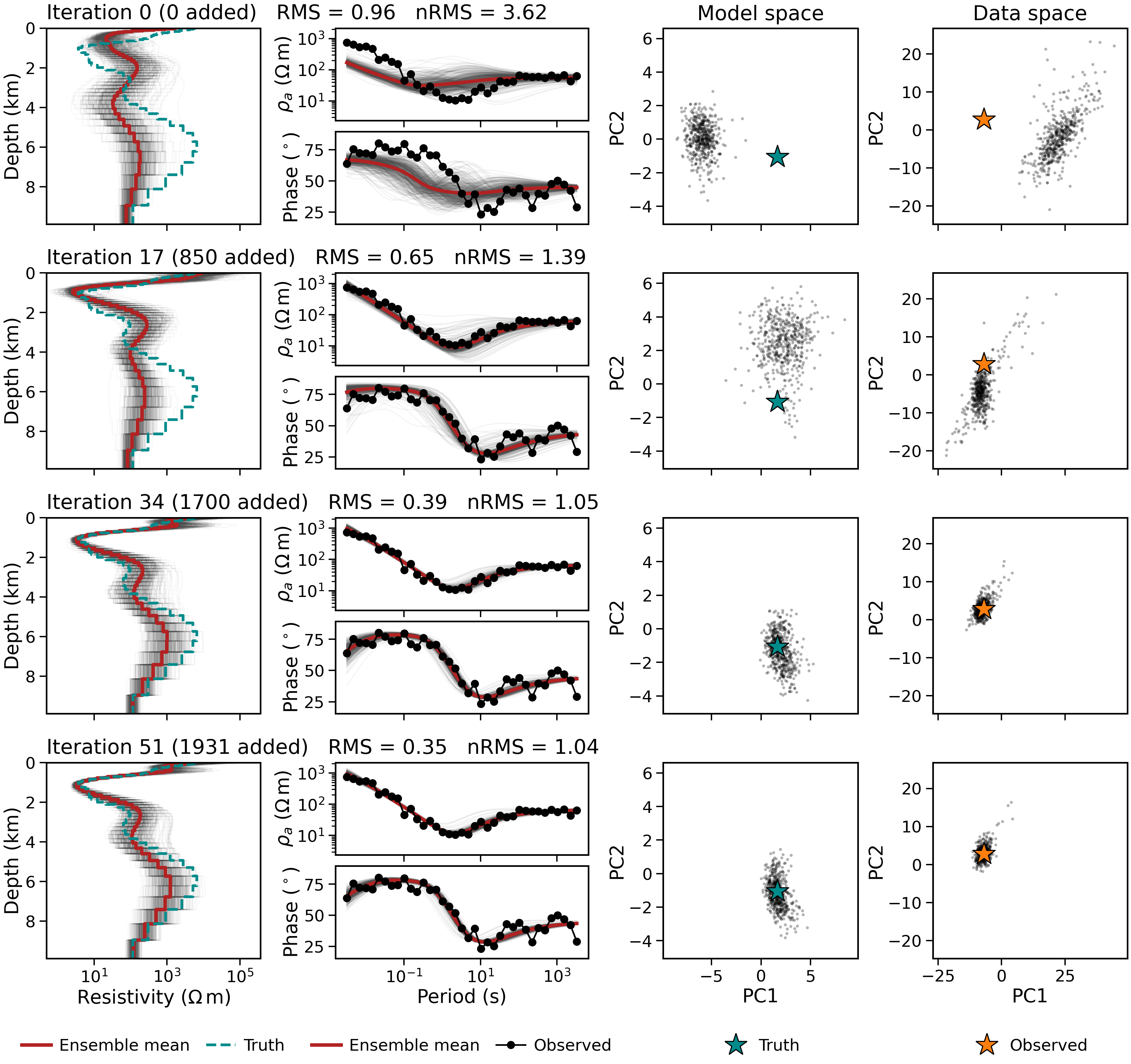}
\caption{
    Estimates for one test case as EnsIOL augments the catalog. Each row is the final estimate (Section~\ref{sec:estimate}) from the catalog after the indicated iteration (models added in parentheses, RMS error and nRMS in the title; the top row is the original catalog). Columns (left to right): (1) resistivity models, with individual estimates in gray, the ensemble mean in red, and the true model in cyan dashed; (2) apparent resistivity (top) and phase (bottom), with responses from individual models in gray, the ensemble-mean response in red, and observed data in black; (3) model-space and (4) data-space projections onto the first two principal components (PCs), with one PC basis for all rows of each space; cyan and orange stars mark the true model and observed data.
}
\label{fig:evolution}
\end{figure}

\begin{figure}[!t]
\centering
\includegraphics[width=0.88\columnwidth]{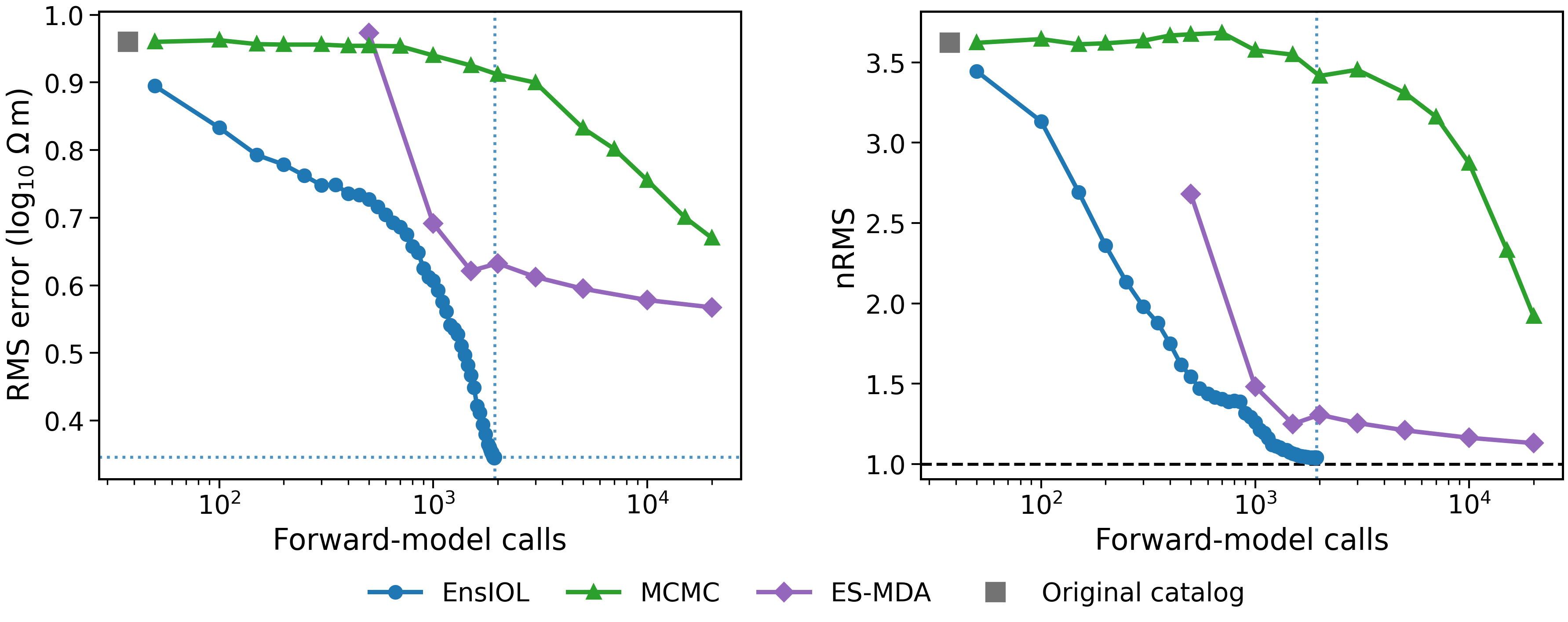}
\caption{
    RMS error (left) and nRMS data misfit (right) of the estimate against forward model calls for the test case of Fig.~\ref{fig:evolution}. EnsIOL (blue) and MCMC (green) add models to the original catalog in stages, and each marker is the estimate after that many calls. Each ES-MDA marker (purple) is a separate run with 2 to 41 passes (500 to 20{,}000 calls). The gray square is the original catalog (0 calls). The dotted lines mark the final cost (both panels) and RMS error (left) of EnsIOL, and the dashed line marks nRMS $=1$.
}
\label{fig:cost}
\end{figure}

Fig.~\ref{fig:evolution} shows the estimates for one test case contracting around both the true model and the observation as the catalog grows. After 1{,}931 forward calls, EnsIOL reaches an RMS error of 0.35 and an nRMS misfit of 1.04, whereas the MCMC states added to the catalog reach 0.67 and 1.92 after 20{,}000 calls and ES-MDA reaches 0.62 and 1.25 with 1{,}500 calls and 0.57 and 1.13 with 20{,}000 (Fig.~\ref{fig:cost}).

Over all 100 cases (Table~\ref{tab:synthetic}), EnsIOL reduces both the RMS error and the nRMS in every case, using 1{,}506 calls on average. The RMS error falls by a median of 0.39 (interquartile range 0.26 to 0.52), from 0.005 in the least improved case to 0.89 in the most, and the nRMS after augmentation has a median of 0.97 and a maximum of 1.37. The mean RMS error falls from 0.90 to 0.50 and the mean nRMS from 3.65 to 0.99, whereas ES-MDA with 1{,}500 calls reaches 0.63 and 1.09, and the MCMC states added to the catalog with 20{,}000 calls reach 0.66 and 1.75, so conditioning on the observation alone is not sufficient. ES-MDA fits the data nearly as well but leaves a larger error (EnsIOL is lower in 83 of 100 cases) and the narrowest ensemble ($U$ of 1.9, coverage 51\%). With EnsIOL, the uncertainty factor $U$ narrows from 4.6 to 3.0 and the coverage rises from 48\% to 71\%, still below the nominal 95\%, so the spread is too narrow.

Without Steps 2 and 3, candidates come from the backward update alone, the loop stalls after 1{,}258 calls on average, and the RMS error and nRMS are 0.61 and 1.44, so Steps 2 and 3 account for much of the gain.

\begin{table}[!t]
\centering
\caption{Means over the 100 synthetic test cases.}
\label{tab:synthetic}
\footnotesize
\setlength{\tabcolsep}{3.5pt}
\begin{tabular}{lccccc}
\toprule
Method & Forward Calls & RMS & nRMS & $U$ & Coverage \\
\midrule
Original catalog & 0 & 0.90 & 3.65 & 4.6 & 48\% \\
EnsIOL & 1506 & 0.50 & 0.99 & 3.0 & 71\% \\
ES-MDA & 1500 & 0.63 & 1.09 & 1.9 & 51\% \\
EnsIOL, no Steps 2--3 & 1258 & 0.61 & 1.44 & 2.7 & 55\% \\
MCMC & 20000 & 0.66 & 1.75 & 3.6 & 66\% \\
\bottomrule
\end{tabular}
\end{table}

\subsection{Field application}
\label{sec:field}
We use 52 of the 70 stations of the Kilauea Volcano MT survey \cite{hoversten_MagnetotelluricInvestigationsKilauea_2022} with at least 10 frequencies (periods of about 0.01 to 1{,}000~s), as stations with fewer frequencies gave highly uncertain estimates. As the full impedance tensor is not interpretable in a strictly 1D framework, each station is represented by rotationally invariant 1D responses \cite{weaver_CharacterizationMagnetotelluricTensor_2000}, which discard directional information and higher-dimensional structure, and the catalog responses are interpolated to the frequencies of each station.

\begin{figure}[!t]
\centering
\includegraphics[width=0.8\columnwidth]{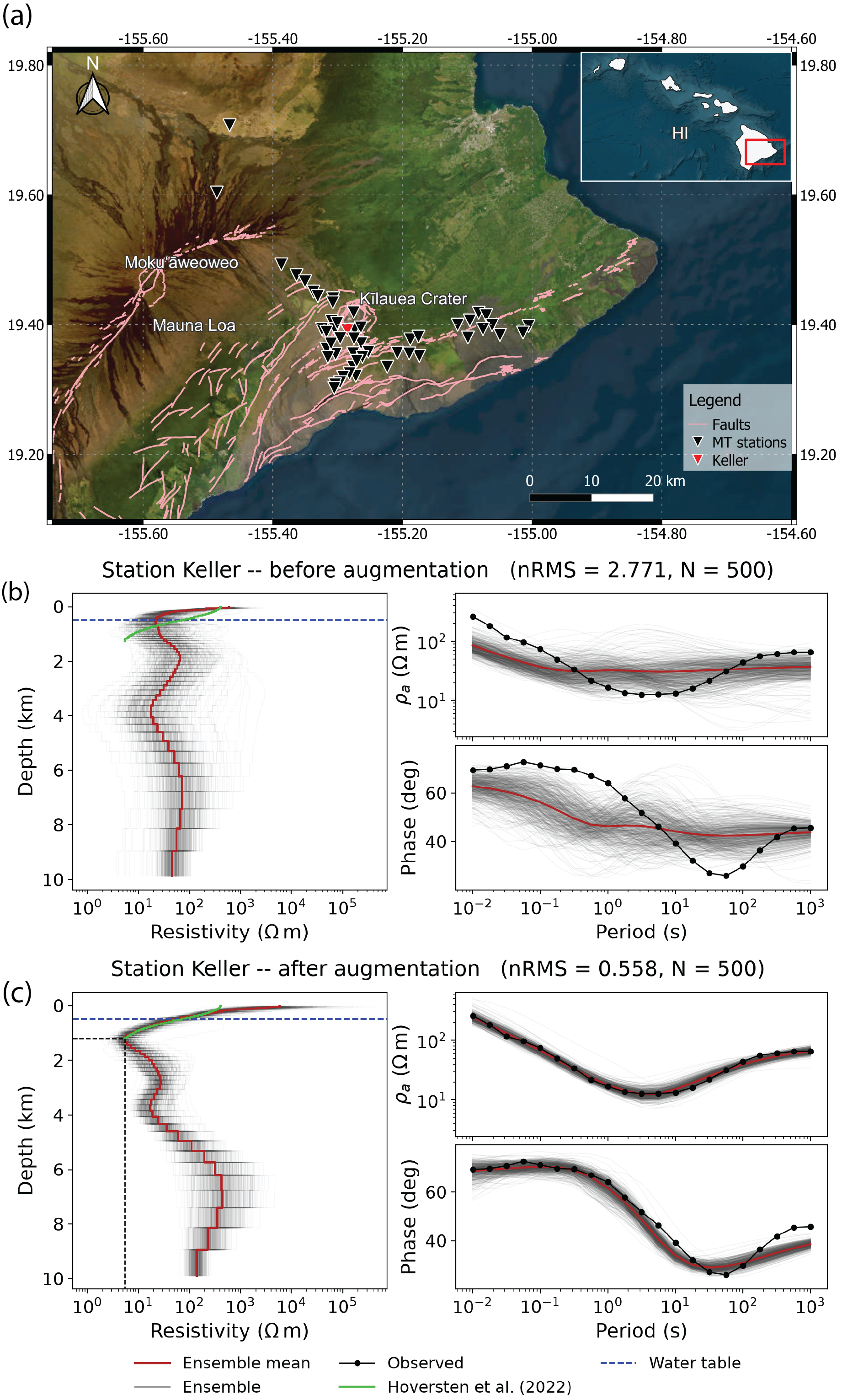}
\caption{
    Field application. (a) MT stations (black triangles), station Keller (red), and Quaternary faults (pink) \cite{USGS_2006_Qfault}; the inset locates the area on Hawaii. Station Keller (b) before and (c) after augmentation: the ensemble of resistivity estimates and its mean (left), and the apparent resistivity and phase they simulate, against the observation (right). The green line is the 3D resistivity model of Hoversten et al.~\cite{hoversten_MagnetotelluricInvestigationsKilauea_2022} at Keller (digitized) and the blue dashed line is the water table at 0.49~km; in (c), black dashed lines mark the minimum resistivity of the ensemble mean and its depth.
}
\label{fig:field}
\end{figure}

Fig.~\ref{fig:field} shows the stations and, for station Keller, the estimates before and after augmentation and the 3D model of Hoversten et al.~\cite{hoversten_MagnetotelluricInvestigationsKilauea_2022}. The nRMS misfit falls from 2.77 to 0.56, and the minimum resistivity of the ensemble mean (5.38~$\Omega$m at 1.155 to 1.243~km depth) coincides in value and depth with that of the 3D model of Hoversten et al. for the same survey (about 5.4~$\Omega$m at 1.2~km; Fig.~\ref{fig:field}c). Across the 52 stations, the nRMS decreases at every station, from a mean of 3.10 to 1.41 with 1{,}381 forward calls on average.

\section{Discussion}
\label{sec:discussion}
In the field data the true resistivity is unknown, so the lower nRMS at all stations shows a better fit to the data but not, by itself, a more accurate model. The only independent check is station Keller, near a borehole with an induction resistivity log \cite{keller_ResultsExperimentalDrill_1979, hoversten_MagnetotelluricInvestigationsKilauea_2022}. Below the water table, the augmented estimate, the induction log, and the 3D model of Hoversten et al.~\cite{hoversten_MagnetotelluricInvestigationsKilauea_2022} show the same general trend, with a conductive zone near 1.2~km; the log is plotted against the 3D model in Fig.~10 of that paper, and our Fig.~\ref{fig:field}c compares the estimate with that model. The induction log is higher than either inverted estimate (about 8--28~$\Omega$m near the minimum, against 5.4~$\Omega$m) and Hoversten et al.~\cite{hoversten_MagnetotelluricInvestigationsKilauea_2022} attribute such differences to drilling-induced cooling and to the much smaller volume that the borehole samples. The 3D model is an inversion of the same survey, so it is a consistency check.

EnsIOL has three limitations. First, the spread is too narrow. In the synthetic tests the nominal 95\% interval contains the true resistivity in only 71\% of layers (Table~\ref{tab:synthetic}). A mean $U$ of 3.0 is a half width of 0.48 in $\log_{10}$ resistivity, whereas the RMS error is 0.50, and covering 95\% of Gaussian errors of that size would take a half width near 0.98, so the spread understates the error by about a factor of two. $U$, including at the field stations, is therefore not a calibrated 95\% interval. We did not test the cause, which may be the finite ensemble of 500 members or the linearization in a single update. Second, the estimate is a single linear EnsCGP update, so misfit can persist for strongly nonlinear forward operators, which the residual network of the NPI \cite{kim_NPI_2026} was designed to address. Third, the catalog stays in the 30-dimensional span of the original one (Section~\ref{sec:candidate_selection}), so EnsIOL cannot add structure the prior lacks. What it changes is where in that span the catalog has members: it adds members near the data, so the nearest neighbors and their covariances describe the neighborhood of the observation, not the bulk of the prior. The synthetic test models lie in the span; for the field data this is unknown, and the remaining misfit (1.41 on average) may include structure outside of it. We selected the 500 neighbors by cosine distance, which does not depend on the assumed noise level. A distance weighted by the noise level started from a lower RMS error (0.81) and reached a similar final RMS error (0.49) and nRMS (0.98) with fewer calls (1{,}069 on average), so the two choices are comparable.

\section{Conclusions}
\label{sec:conclusions}
We introduced EnsIOL, which adapts a prior ensemble to a new geologic setting by augmenting a catalog of models and simulated responses with candidates conditioned on each observation. With about 1{,}500 forward calls per synthetic case, EnsIOL lowered the mean RMS error from 0.90 to 0.50, below the 0.63 of ES-MDA at the same cost. On Kilauea field data, augmenting a catalog derived from Gabbs Valley lowered the data misfit at all stations, from a mean of 3.10 to 1.41, and at station Keller, the estimate follows the depth trend of a nearby induction log. Future work will address the narrow spread, the span constraint, and the remaining nonlinearity.

\section*{Acknowledgments}
The authors have no conflicts of interest to disclose. This material is based in part upon work supported by the Bangkok Bank, Schmidt Sciences, Community Jameel for Jameel Observatory CREWSnet, and by the MIT Climate Grand Challenges. Codes used in this study are openly available on GitHub and archived on Zenodo \cite{kim_ensiol_mt_2026}. The processed Kilauea MT impedances are available from the OpenEI Geothermal Data Repository \cite{hoversten_KilaueaMagnetotelluricDataset_2022}.

\bibliographystyle{IEEEtran}
\bibliography{EnsIOL}

\vfill

\end{document}